\documentclass[11pt]{article}
\usepackage{amsmath,amssymb,amsthm}
\usepackage{geometry}
\usepackage[hidelinks,bookmarks=false]{hyperref} 

\newcommand{\subjclass}[2][2020]{%
  \let\thefootnote\relax\footnotetext{\textbf{#1 Mathematics Subject Classification.} #2}%
}

\newcommand{\keywords}[1]{%
  \let\thefootnote\relax\footnotetext{\textbf{Keywords.} #1}%
}

\newcommand{\C}{\mathbb{C}}
\newcommand{\R}{\mathbb{R}}
\newcommand{\X}{\mathbf{X}}
\newcommand{\nn}{\mathbf{n}}
\newcommand{\cc}{\mathbf{c}}
\newcommand{\Nt}{\widetilde{\mathbf{N}}_2}

\newtheorem{thm}{Theorem}[section]
\newtheorem{cor}[thm]{Corollary}

\newtheorem{prop}[thm]{Proposition}

\title{Introduction to Differential Geometry of Spherical Coamoebas}
\author{Velichka Milousheva and Mikhail Shkolnikov}
\date{}

\begin{document}

\maketitle

\begin{abstract}
    In this paper, we initiate the differential-geometric study of spherical coamoebas of complex curves in $SL_2(\mathbb{C})$, which are surfaces obtained as the images in $SU(2)\cong S^3$ of holomorphic curves in $SL_2(\mathbb{C})$ under the projection sending every matrix to its unitary component in the product polar decomposition. We obtain a general result that the Gaussian curvature of spherical coamoebas of holomorphic curves is less than or equal to $1,$ and study in detail the cases of spherical coamoebas of lines and conics, with the former being the hemispheres of great spheres, and finding both minimal and non-minimal surface examples among them. In addition, we provide examples of rational curves of arbitrary degree with minimal  spherical coamoebas.
\end{abstract}


\section{Introduction}
Correspondences between embedded surfaces with special curvature properties and holomorphic curves in complex manifolds go back to the middle of the nineteenth century, the first example being Enneper--Weierstrass  parametrization (see \cite{Enneper1864} and \cite{Weierstrass1866}) of minimal surfaces in $\mathbb{R}^3,$ which was later extended by Eisenhart \cite{Eisenhart1912} to the case of minimal surfaces in $\mathbb{R}^4$ and then by Beckenbach \cite{Beckenbach1933} to higher-dimensional Euclidean spaces. The applications of this method are numerous, starting from the study of minimal surfaces themselves, to topology (such as canonical Heegaard splitting of the three-torus \cite{Frohman1986}) and mathematical physics (for instance in the AdS/CFT Correspondence \cite{HeHuangKruczenski2018} and soft condensed matter \cite{Schoen1970,ShanThomas2024}). 

A classical advance in this direction, now
almost forty years old, is the result of Bryant \cite{Bryant1987} representing surfaces of constant mean curvature one in the hyperbolic three-space as images of null-holomorphic curves in $SL_2(\mathbb{C})$ under the projection given by the action of this group on a fixed reference point of $\mathbb{H}^3.$  The condition of null-holomorphicity combines the usual Cauchy-Riemann equations with the geometric condition of the tangent line to the complex curve being part of the null-cone given by $\det=0$ after parallel transporting it to pass through the origin.  

The same projection was used at the turn of the millennium by José A. Gálvez, Antonio Martínez, and Francisco Milán \cite{GalvezMartinezMilan2000} who have shown that flat surfaces in $\mathbb{H}^3$ are the projection of holomorphic Legendrian curves in $SL_2(\mathbb{C}).$ Similarly to more conventional real contact geometry, one calls a curve Legendrian in a complex $2n+1$ manifold equipped with a holomorphic one-form $\eta,$ which satisfies the maximal non-integrability condition $\eta\wedge (d\eta)^n\neq 0,$ if the restriction of this form to the curve vanishes identically.

The holomorphic contact form on $SL_2(\mathbb{C})$ appearing implicitly in the previous paragraph can be constructed more or less intrinsically in the following way. Start with the Maurer--Cartan form $w$ on $SL_2(\mathbb{C})$ satisfying the equation $dw+w\wedge w=0$ and given explicitly by $w(A)=A^{-1}dA.$ Note that the $\det=1$ condition on $A$ implies that $\operatorname{tr}(A^{-1}dA)=0;$ in other words, the Maurer--Cartan form is a holomorphic one-form with values in the
Lie algebra $\mathfrak{sl}_2(\mathbb{C})$. Thus, the diagonal elements of this form seen as a 2-by-2 matrix are opposite to each other, and one takes either of those to play the role of the contact form on $SL_2(\mathbb{C}).$

The null-holomorphicity of Bryant can be formulated in similar terms. Consider the quadratic differential $\phi$ given by the determinant of the Maurer--Cartan form (instead of the exterior product of one-forms, take their symmetrized tensor product), which is seen as a holomorphic section of the second symmetric power of the cotangent bundle on $SL_2(\mathbb{C})$ -- the Cartan--Killing bilinear form. Then, a curve is null-holomorphic if and only if the restriction of $\phi$ to the curve vanishes identically. 

The projection $SL_2(\mathbb{C})\rightarrow \mathbb{H}^3$ used in the  two parametrizations above of special classes of surfaces is a trivial fiber bundle with $S^3$ as a fiber. Algebraically, this splitting is realized by the polar decomposition $A=PU,$ where $P$ is Hermitian positive-definite and $U$ is unitary, and the determinants of both $P$ and $U$ are equal to $1,$ as the projection is given by $A\mapsto AA^*=P^2.$ Here we use the space of Hermitian positive-definite matrices with unit determinant as a model for $\mathbb{H}^3.$ Indeed, the space of all 2-by-2 Hermitian matrices is a four-dimensional vector space, and the determinant defines a quadratic form of signature $(1,3)$ on it; the condition $\det=1$ defines a two-sheeted hyperboloid with components corresponding to positive or negative definite matrices. Restricting $-\det$ to either of the two sheets defines a Riemannian metric of constant sectional curvature $-1.$ 

The focus of the present paper is on the images of complex curves called \textit{spherical coamoebas} \cite{MikhalkinShkolnikov2022}, under the ``dual'' projection $SL_2(\mathbb{C})\rightarrow SU(2)$ defined by sending a matrix $A$ to its unitary component $U$ in the polar decomposition of the previous paragraph. This projection is also trivial topologically, but unlike the projection to the hyperbolic space, the projection to $S^3$ is not proper, so spherical coamoebas don't have to be closed subsets of $SU(2),$ which is itself compact being homeomorphic to the three-dimensional sphere. The latter statement follows trivially if one recalls that every element $U\in SU(2)$ can be written as 
$$U=\begin{pmatrix}
    u&v\\-\bar v&\bar u 
\end{pmatrix},\ u,v\in\mathbb{C},$$
and $1=\det(U)=|u|^2+|v|^2.$ This identification with $S^3$ is more than just a homeomorphism, i.e. we think of $SU(2)$ as of a Riemannian manifold with the metric being induced from the standard flat Euclidean metric on $\mathbb{R}^4$ via the embedding $U\in SU(2)\mapsto (\Re u,\Im u, \Re v,\Im v)\in\mathbb{R}^4.$

One general result  is the following.
\vspace{4pt}
\noindent

\textbf{Theorem}: Let $\mathbf{c}$ be a holomorphic curve in  $SL_2(\mathbb{C})$ such that
the restriction of the projection $\varkappa^\circ: SL_2(\C)\to SU(2)\cong S^3$ to $\mathbf{c}$  is an immersion. Then its spherical coamoeba
$\varkappa^\circ(\mathbf{c})\subset S^3$ is a surface of Gaussian curvature
$K\le 1$ at every point. 

\vspace{8pt}

The structure of the paper is as follows. The current Section 1 is the introduction from differential-geometric perspective, Sections 2 and 3 contain necessary preliminaries, and Section 4 is dedicated to computing two concrete examples of spherical coamoebas which turn out to be minimal surfaces. In Section 5 we consider the case of general conics which accidentally leads to the proof of the refined version of the above theorem. Section 6 provides an example of a non-minimal spherical coamoeba of a conic, and Section 7 gives tropical and algebro-geometric motivation to the content of the paper, as well as a broader perspective on its context and suggestions for future work. 

\vspace{8pt}

\section{Hyperbolic amoebas and spherical coamoebas}

\noindent
Let us consider the matrix group
\[
SL_2(\C)=\left\{A=\begin{pmatrix} a_{1,1}&a_{1,2}\\ a_{2,1}& a_{2,2}\end{pmatrix}:\ a_{1,1},a_{1,2},a_{2,1},a_{2,2}\in\C,\ \ a_{1,1}a_{2,2}-a_{1,2}a_{2,1}=1\right\}.
\]
In terms of geometry, $SL_2(\C)\subset\C^4$ is a complex manifold of complex dimension 3. If $A\in SL_2(\C)$, then
\[
A^{-1}=\begin{pmatrix} a_{2,2}&-a_{1,2}\\ -a_{2,1}&a_{1,1}\end{pmatrix}.
\]

\vskip 3mm
The Maurer--Cartan form $w$ for $SL_2(\C)$ is defined by $w:=A^{-1}dA$. Direct computations give
\[
A^{-1}dA=\begin{pmatrix} a_{2,2}&-a_{1,2}\\ -a_{2,1}&a_{1,1}\end{pmatrix}\begin{pmatrix} da_{1,1}&da_{1,2}\\ da_{2,1}&da_{2,2}\end{pmatrix}
=\begin{pmatrix} a_{2,2}\,(da_{1,1})-a_{1,2}\,(da_{2,1}) & a_{2,2}\,(da_{1,2})-a_{1,2}\,(da_{2,2})\\ -a_{2,1}\,(da_{1,1})+a_{1,1}\,(da_{2,1}) & -a_{2,1}\,(da_{1,2})+a_{1,1}\,(da_{2,2})\end{pmatrix}.
\]
Hence
\(
\operatorname{tr}w=a_{2,2}\,(da_{1,1})-a_{1,2}\,(da_{2,1})+a_{1,1}\,(da_{2,2})-a_{2,1}\,(da_{1,2})=d(a_{1,1}a_{2,2})-d(a_{1,2}a_{2,1})=d(a_{1,1}a_{2,2}-a_{1,2}a_{2,1})=0,
\)
i.e. $w$ is a matrix with zero trace. Consequently, the Maurer--Cartan form takes values in the Lie algebra $\mathfrak{sl}_2(\C)$ of the traceless $2\times2$ complex matrices.

\vskip 3mm
If we consider the standard basis of $\mathfrak{sl}_2(\C)$ given by
\[
e=\begin{pmatrix}0&1\\0&0\end{pmatrix},\qquad f=\begin{pmatrix}0&0\\1&0\end{pmatrix},\qquad h=\begin{pmatrix}1&0\\0&-1\end{pmatrix},
\]
then $w$ can be decomposed as follows: $w=w^h\,h+w^e\,e+w^f\,f$, where
\[
w^h=a_{2,2}\,(da_{1,1})-a_{1,2}\,(da_{2,1}),\qquad w^e=a_{2,2}\,(da_{1,2})-a_{1,2}\,(da_{2,2}),\qquad w^f=a_{1,1}\,(da_{2,1})-a_{2,1}\,(da_{1,1}).
\]
Using these formulas and $[h,e]=2e$, $[h,f]=-2f$, $[e,f]=h$, one can verify that $w$ satisfies the Maurer--Cartan equation
\[
dw+w\wedge w=0.
\]

\vskip 3mm
The Cartan--Killing form is the bilinear form
\[
\phi:=\det\left(A^{-1}dA\right),
\]
where the multiplication is symmetric, i.e. instead of the wedge product $\alpha\wedge\beta=-\beta\wedge\alpha$ we use the symmetric tensor product $\alpha\odot\beta=\beta\odot\alpha$. Since $\det A^{-1}=1$, we get
\[
\phi=da_{1,1}\odot da_{2,2}-da_{2,1}\odot da_{1,2}.
\]

\vskip 3mm
The Maurer--Cartan form is of the type
\[
w=\begin{pmatrix}\psi&*\\ *&-\psi\end{pmatrix},\qquad \psi=w^h=a_{2,2}\,(da_{1,1})-a_{1,2}\,(da_{2,1}),
\]
and the holomorphic one-form $\psi$ satisfies $\psi\wedge d\psi\neq0$. Indeed, by the  Maurer--Cartan equation $dw^h=-w^e\wedge w^f$, hence 
$\psi\wedge d\psi =- w^h\wedge w^e\wedge w^f$, a nowhere vanishing left-invariant 3-form.

\vskip 3mm
\noindent
\textbf{Definition 1}: A \emph{null holomorphic curve} in $SL_2(\C)$ is a holomorphic immersion $\cc: M\to SL_2(\C)$ of a Riemann surface $M$ such that $\cc^*\phi=0$.

\vskip 2mm
\noindent
\textbf{Definition 2}: A \emph{holomorphic Legendrian curve} in $SL_2(\C)$ is a holomorphic immersion $\cc: M\to SL_2(\C)$ of a Riemann surface $M$ such that $\cc^*\psi=0$.

\vspace{10pt}

If $A\in SL_2(\C)$, there is a unique polar decomposition
\[
A=PU,
\]
where $U$ is a unitary matrix, $UU^*=1$, $P$ is self-adjoint and positive definite, $P=P^*>0$, and $\det P=\det U=1$. Here ${}^*$ denotes the Hermitian conjugation:
\[
\begin{pmatrix} a_{1,1}&a_{1,2}\\ a_{2,1}&a_{2,2}\end{pmatrix}^{*}=\begin{pmatrix} \bar a_{1,1}&\bar a_{2,1}\\ \bar a_{1,2}&\bar a_{2,2}\end{pmatrix}.
\]
Note that the unitary factor does not depend on the order of the factors: if $A=UP'$ with $P'=P'^*>0$, then $A=(UP'U^*)\,U$.

\vskip 3mm
The unitary factor $U$ belongs to $SU(2)\cong S^3$. Indeed,
\[
U=\begin{pmatrix} v&w\\ -\bar w&\bar v\end{pmatrix},\qquad \det U=|v|^2+|w|^2=1,
\]
which is the quadratic form with respect to which $SU(2)$ is a sphere. The factor $P$ belongs to
\[
\mathbb{H}^3=\{P\in M_{2\times2}(\C):\ P=P^*,\ P>0,\ \det P=1\}
=\left\{\begin{pmatrix} a&z\\ \bar z&b\end{pmatrix}:\ a,b>0,\ z\in\C,\ ab-|z|^2=1\right\}.
\]
Using the parametrization $a=x_0+x_1$, $b=x_0-x_1$, $z=x_2+ix_3$, we get
\[
\det\begin{pmatrix} a&z\\ \bar z&b\end{pmatrix}=ab-|z|^2=x_0^2-x_1^2-x_2^2-x_3^2.
\]
Thus the determinant defines a quadratic form of signature $(1,3)$, the Hermitian matrices form a model of  Minkowski space, and $\mathbb{H}^3$ is a model of the hyperbolic space, see \cite{Thurston1997} for  more details on this construction.

\vskip 3mm
So, we have two projections:
\[
\varkappa: SL_2(\C)\to\mathbb{H}^3,\quad A\mapsto AA^*=P^2,\qquad\qquad
\varkappa^\circ: SL_2(\C)\to SU(2)\cong S^3,\quad A\mapsto U,
\]
called the \textit{hyperbolic amoeba map} and the \textit{spherical coamoeba map}, respectively, and $SL_2(\C)\cong\mathbb{H}^3\times S^3$.

Let $\cc$ be a complex curve in $SL_2(\C)$. Then $\cc$ is projected into two surfaces: the surface $\mathcal{A}=\varkappa(\cc)\subset\mathbb{H}^3$, called the \emph{hyperbolic amoeba} of $\cc$, and the surface $\mathcal{CA}=\varkappa^\circ(\cc)\subset S^3$, called the \emph{spherical coamoeba} of $\cc$.

\vskip 3mm
We recall two fundamental results for the projection $\varkappa$ due to R.~Bryant and of J.~A.~G\'alvez, A.~Mart\'inez and F.~Mil\'an:

\vskip 2mm
\noindent
\textbf{Theorem 1} (R.~Bryant, \cite{Bryant1987}): A simply connected surface $S\subset\mathbb{H}^3$ is a surface of constant mean curvature one if and only if there exists a null holomorphic curve $g: M\hookrightarrow SL_2(\C)$ such that $\varkappa(g(M))=S$.

\vskip 2mm
\noindent
\textbf{Theorem 2} (J.~A.~G\'alvez, A.~Mart\'inez, F.~Mil\'an, \cite{GalvezMartinezMilan2000}): Flat simply connected surfaces in $\mathbb{H}^3$ are images under $\varkappa$ of holomorphic Legendrian curves in $SL_2(\C)$.

 \vskip 2mm
 These two results motivated our interest in studying the differential-geometric properties of the spherical coamoeba $\varkappa^\circ(\cc)\subset S^3$.

\vskip 2mm
Below, we explain how to compute the projections.
Let $A=PU$ be the polar decomposition \cite{Autonne1902} of $A\in SL_2(\C)$. Then $U=P^{-1}A$, $\varkappa^\circ(A)=U$, and
\[
\varkappa(A)=AA^*=PUU^*P^*=PP^*=P^2.
\]
Hence $P=\sqrt{AA^*}$, which is inconvenient to compute directly. Instead, we use the Cayley--Hamilton theorem: every $B\in M_{2\times2}(\C)$ satisfies
\[
B^2-\operatorname{tr}(B)\,B+\det(B)\,\mathbf{1}=0,
\]
where $\mathbf{1}$ is the identity matrix. Applying it to $B=P$, with $P^2=AA^*$ and $\det P=1$, we get $AA^*-\operatorname{tr}(P)\,P+\mathbf{1}=0$, i.e.
\[
P=\frac{1}{\operatorname{tr}(P)}\,\big(AA^*+\mathbf{1}\big).
\]
For every $2\times2$ matrix $B$ with $\det B=1$ we have $(B+\mathbf{1})^{-1}=\det(B+\mathbf{1})^{-1}\,(B^{-1}+\mathbf{1})$. Applying this to $B=AA^*$, we obtain
\[
U=P^{-1}A=\frac{\operatorname{tr}(P)}{\det(AA^*+\mathbf{1})}\,\big((A^*)^{-1}A^{-1}+\mathbf{1}\big)A=\frac{\operatorname{tr}(P)}{\det(AA^*+\mathbf{1})}\,\big((A^*)^{-1}+A\big),
\]
where the scalar factor is positive. Normalizing so that $\det U=1$, we obtain
\[
\varkappa^\circ(A)=\frac{(A^*)^{-1}+A}{\sqrt{\det\big((A^*)^{-1}+A\big)}}.
\]

\section{$SL_2(\C)$ as a quadric in $\C^4$}\label{sec:quadric}

\noindent
The group $SL_2(\C)$ consisting of matrices $A=\begin{pmatrix} a_{1,1}&a_{1,2}\\ a_{2,1}& a_{2,2}\end{pmatrix}$ satisfying $\det (A)=1$, can be considered as a quadratic hypersurface in $\C^4$. Indeed, let us express
\[
a_{1,1}=z_0+iz_1,\qquad a_{2,2}=z_0-iz_1,\qquad a_{1,2}=-z_2-iz_3,\qquad a_{2,1}=z_2-iz_3,\qquad z_j\in\C;
\]
this is a linear change of coordinates with determinant $4$. Then
\[
\det A=(z_0+iz_1)(z_0-iz_1)-(-z_2-iz_3)(z_2-iz_3)=z_0^2+z_1^2+z_2^2+z_3^2,
\]
and hence
\[
SL_2(\C)=Q:=\Big\{z\in\C^4:\ \sum_{j=0}^3z_j^2=1\Big\}.
\]
The quadric $Q: \displaystyle{\sum_{j=0}^3z_j^2=1}$ is the complexification of $SU(2)$, i.e. $SL_2(\C)\cong SU(2)_\C$; the real points of $Q$ form the sphere $S^3=SU(2)$.

\vskip 3mm
This description is adapted to the projection $\varkappa^\circ$. Let $A(z)$ denote the matrix with entries $a_{1,1},a_{1,2},a_{2,1},a_{2,2}$ given above. A direct computation shows that $\big(A(z)^*\big)^{-1}=A(\bar z)$ for $z\in Q$. Hence $(A^*)^{-1}+A=A(2\operatorname{Re}z)$, $\det\big((A^*)^{-1}+A\big)=4\,|\operatorname{Re}z|^2$, and
\[
\varkappa^\circ\big(A(z)\big)=A\Big(\frac{\operatorname{Re}z}{|\operatorname{Re}z|}\Big).
\]

\vskip 2mm

Thus, in the coordinates $z_j$, the projection $\varkappa^\circ$ is given by $z\mapsto\operatorname{Re}z/|\operatorname{Re}z|$. Note that $|\operatorname{Re}z|^2=1+|\operatorname{Im}z|^2\ge1$ for $z\in Q$.

\vskip 2mm

Note that this projection is a real algebraic function, therefore spherical coamoebas of complex algebraic curves lying on $SL_2(\mathbb{C})\subset\mathbb{C}^4$ are semi-algebraic varieties, typically of dimension two. Recall that algebraic complex curve in $\mathbb{C}^4$ is represented by a complex one-dimensional solution set of a system equations (for \textit{complete intersection curves}, this number of equation is three, but some curves need additional equation to eliminate extra irreducible components). Locally, every curve is parametrized by a single complex parameter $z$, and each coordinate satisfies the Cauchy-Riemann equations in terms of real and imaginary part of $z.$

As an example, we will  consider the line
\[
\cc=\left\{A=\begin{pmatrix}1&z\\0&1\end{pmatrix}:\ z\in\C\right\}\subset SL_2(\C).
\]
Then
\[
\varkappa(A)=AA^*=\begin{pmatrix}1&z\\0&1\end{pmatrix}\begin{pmatrix}1&0\\ \bar z&1\end{pmatrix}=\begin{pmatrix}1+|z|^2&z\\ \bar z&1\end{pmatrix},
\]
which gives a parametrization of a horosphere in $\mathbb{H}^3$ (in the coordinates above, the intersection of $\mathbb{H}^3$ with the hyperplane $x_0-x_1=1$).

\vskip 2mm
Further, $(A^*)^{-1}=\begin{pmatrix}1&0\\ -\bar z&1\end{pmatrix}$, and hence
\[
\varkappa^\circ(A)=\frac{1}{\sqrt{4+|z|^2}}\begin{pmatrix}2&z\\ -\bar z&2\end{pmatrix}.
\]
Replacing $z$ by $2z$, we see that $\varkappa^\circ(\cc)$ is parametrized by
\[
\frac{1}{\sqrt{1+|z|^2}}\begin{pmatrix}1&z\\ -\bar z&1\end{pmatrix},\qquad z\in\C.
\]
Consequently,
\[
\varkappa^\circ(\cc)=\left\{\begin{pmatrix}v&w\\ -\bar w&v\end{pmatrix}:\ v\in\R,\ v>0,\ w\in\C,\ v^2+|w|^2=1\right\},
\]
i.e. the spherical coamoeba of $\cc$ is a hemisphere in $S^3$, namely an open hemisphere of the great $2$-sphere $S^3\cap\{\operatorname{Im}v=0\}$. 

In fact, this example generalizes to all other lines which belong to $SL_2(\mathbb{C})$. Such a line is parametrized by $$z\in\mathbb{C}\mapsto A+Bz\in SL_2(\mathbb{C})$$
with $\det(A)=1,$ $\det(A+B)=1$ and $\det(B)=0,$ with $B\neq 0.$ The spherical coamoeba map is the composition of the linear map on $SL_2(\mathbb{C})$ given by $C\mapsto C+(C^*)^{-1}$ and the normalization-rescaling to the matrices of determinant one. The former transforms our line to an affine two-plane not passing through zero in the four-dimensional real vector space of matrices of the form $$\begin{pmatrix}u&v\\-\bar v& \bar u \end{pmatrix}, \text{\ where\ } u,v\in\mathbb{C}.$$ This two-plane is parallel to a plane spanned by two non-proportional matrices $B+(B^*)^{adj}$ and $i(B-(B^*)^{adj}),$ where \textit{adj} refers to the adjugate matrix -- in fact, the two of them are orthogonal due to $\det B=0$. The normalization to the unitary matrices is seen as the radial projection to the 3-sphere $SU(2)$ -- it sends every affine plane not passing through zero to a hemisphere of a great 2-sphere. The boundary of this hemisphere is a great circle cut by the corresponding linear 2-plane. Here we also see that the boundary of the coamoeba is determined by the line's point at infinity.

\vskip 2mm
Further, we consider conic curves in $SL_2(\C)$.  A \textit{conic curve} in $SL_2(\C)$ is the intersection
\[
\mathcal{C}=Q\cap H_a\cap H_b
\]
of $Q$ with two hyperplanes ($3$-planes)
\[
H_a:\ \mathbf a\cdot z=\sum_{j=0}^3a_jz_j=1,\qquad H_b:\ \mathbf b\cdot z=\sum_{j=0}^3b_jz_j=1,
\]
where $\mathbf a,\mathbf b\in\C^4$ are linearly independent and $\mathbf a\cdot z=\sum_ja_jz_j$ is the scalar product. 

Note that this definition excludes the sections of $SL_2(\mathbb{C})$ by linear
$2$-planes, i.e. $2$-planes passing through $0$; we call them \emph{central conics}
and do not study them systematically here. Their spherical coamoebas may
degenerate: for instance, the diagonal matrices in $SL_2(\mathbb{C})$ form the
central conic $z_2=z_3=0$, and its spherical coamoeba is the set of diagonal
matrices in $SU(2)$, which is a great circle and not a surface.
\section{Examples of minimal spherical coamoebas}\label{sec:example0}

\noindent
\subsection{A minimal totally geodesic example}
Let us consider the conic curve $\cc=Q\cap H_a\cap H_b$ determined by
\[
H_a:\ z_2=1,\qquad H_b:\ z_3=1,\qquad Q:\ z_0^2+z_1^2+z_2^2+z_3^2=1.
\]
Then the points of $\cc$ satisfy
\[
z_0^2+z_1^2=-1;
\]
in particular, $\cc$ has no real points.

\vskip 2mm
Setting $z_1=\lambda z_0+i$, $\lambda\in\C$, we get $z_0^2+(\lambda z_0+i)^2=-1$, i.e. $z_0^2(\lambda^2+1)+2\lambda i\,z_0=0$. This gives the complex parametrization
\[
\cc:\ z(\lambda)=\Big(-\frac{2\lambda i}{\lambda^2+1},\ \frac{(1-\lambda^2)\,i}{\lambda^2+1},\ 1,\ 1\Big),\qquad \lambda\in\C\setminus\{\pm i\}.
\]
Let $\lambda=u+iv$ and $D=(u^2-v^2+1)^2+4u^2v^2$. After calculations we get
\[
\operatorname{Re}z(\lambda)=\Big(\frac{-2v(u^2+v^2-1)}{D},\ \frac{4uv}{D},\ 1,\ 1\Big),
\]
\[
\operatorname{Im}z(\lambda)=\Big(\frac{-2u(u^2+v^2+1)}{D},\ \frac{1-(u^2+v^2)^2}{D},\ 0,\ 0\Big).
\]
Since
\[
\|\operatorname{Re}z(\lambda)\|^2=\frac{2(u^2+v^2+1)^2-4v^2}{D},
\]
after normalization we obtain the surface
\[
\X(u,v)=\sqrt{\frac{D}{2(u^2+v^2+1)^2-4v^2}}\;\Big(\frac{-2v(u^2+v^2-1)}{D},\ \frac{4uv}{D},\ 1,\ 1\Big)\subset S^3.
\]

\vskip 2mm
The rational parametrization considered above is the standard  parametrization of the curve $\cc$ from the view point of algebraic geometry. But we can also consider  a trigonometric parametrization of the curve $\cc$. Indeed, since $z_0^2+z_1^2=-1$ is equivalent to $(iz_0)^2+(iz_1)^2=1$, we can set $iz_0=\cos\theta$, $iz_1=\sin\theta$, $\theta\in\C$. Thus we obtain the parametrization
\[
\cc:\ z(\theta)=(-i\cos\theta,\,-i\sin\theta,\,1,\,1),\qquad\theta\in\C,
\]
which we use in the sequel.

Now, we will find the real part of $z(\theta)$. 
Let $\theta=u+iv$. Using $\cos\theta=\cos u\cosh v-i\sin u\sinh v$ and $\sin\theta=\sin u\cosh v+i\cos u\sinh v$, we get
\[
\operatorname{Re}z(\theta)=(-\sin u\sinh v,\ \cos u\sinh v,\ 1,\ 1),\qquad
\operatorname{Im}z(\theta)=(-\cos u\cosh v,\ -\sin u\cosh v,\ 0,\ 0).
\]
Since $\|\operatorname{Re}z(\theta)\|^2=\sinh^2v+2$, after normalization we obtain the following parametrization of the surface:
\begin{equation}\label{E:minimal-ex}
\X(u,v)=\frac{1}{\sqrt{\sinh^2v+2}}\,\big(-\sin u\sinh v,\ \cos u\sinh v,\ 1,\ 1\big).
\end{equation}
For $v=0$ we get the single point
\[
\big(0,\ 0,\ \tfrac{1}{\sqrt2},\ \tfrac{1}{\sqrt2}\big),
\]
while for $v\to\infty$ we get the unit circle $(-\sin u,\cos u,0,0)$ in the $(x_0,x_1)$-plane, where $x_j=\operatorname{Re}z_j$. In fact, since the last two coordinates of $\X(u,v)$ are equal to $(\sinh^2v+2)^{-1/2}\in\big(0,\tfrac{1}{\sqrt2}\big]$, the surface is the open hemisphere $\{x_2=x_3>0\}$ of the totally geodesic $2$-sphere $S^3\cap\{x_2=x_3\}$.

\vskip 2mm
We will study the surface with parametrization \eqref{E:minimal-ex} from the view point of differential geometry. 

First, we will find the tangent vector fields. 
Differentiating $\X$ gives:
\[
\X_u=\frac{\sinh v}{\sqrt{\sinh^2v+2}}\,\big(-\cos u,\ -\sin u,\ 0,\ 0\big),
\]
\[
\X_v=\frac{\cosh v}{(\sinh^2v+2)^{3/2}}\,\big(-2\sin u,\ 2\cos u,\ -\sinh v,\ -\sinh v\big).
\]

By direct computations we obtain the coefficients of the first fundamental form: 
\[
E=\X_u\cdot\X_u=\frac{\sinh^2v}{\sinh^2v+2},\qquad F=\X_u\cdot\X_v=0,\qquad G=\X_v\cdot\X_v=\frac{2\cosh^2v}{(\sinh^2v+2)^2}.
\]
Hence, the first fundamental form is
\[
ds^2=\frac{\sinh^2v}{\sinh^2v+2}\,du^2+\frac{2\cosh^2v}{(\sinh^2v+2)^2}\,dv^2,
\]
and the parametric net $(u,v)$ is orthogonal. Note that $E=0$ for $v=0$, where the parametrization is singular, i.e. 
$\varkappa^\circ|_{\cc}$ is not an immersion there. Since the parameters $(u,-v)$ and $(u+\pi,v)$ give the same point, in what follows we assume $v>0$.

Since $F=0$, the Gauss curvature $K$ can be calculated by the formula
\[
K=-\frac{1}{2\sqrt{EG}}\left(\Big(\frac{G_u}{\sqrt{EG}}\Big)_u+\Big(\frac{E_v}{\sqrt{EG}}\Big)_v\right).
\]
We have $E_u=G_u=0$ and
\[
E_v=\frac{2\sinh2v}{(\sinh^2v+2)^2},\qquad \sqrt{EG}=\frac{\sinh2v}{\sqrt2\,(\sinh^2v+2)^{3/2}},\qquad \frac{E_v}{\sqrt{EG}}=\frac{2\sqrt2}{\sqrt{\sinh^2v+2}}.
\]
Hence
\[
\Big(\frac{E_v}{\sqrt{EG}}\Big)_v=-\frac{\sqrt2\,\sinh2v}{(\sinh^2v+2)^{3/2}},
\]
and consequently
\[
K=1.
\]

\vskip 2mm
We consider the following normal frame field:

$$\nn_1=\X(u,v), \qquad \nn_2=\tfrac{1}{\sqrt2}(0,0,1,-1).$$ 
Note that $\nn_1$ is the radial normal, which is normal to the sphere $S^3$, and $\nn_2$ is the unit normal within $S^3$. The normal vector field  $\nn_2$ is constant.

Now, we will compute the second fundamental form and the  mean curvature with respect to $\nn_1$.
Direct computations give
\[
L_1=\X_{uu}\cdot\nn_1=-\frac{\sinh^2v}{\sinh^2v+2},\qquad M_1=\X_{uv}\cdot\nn_1=0,\qquad N_1=\X_{vv}\cdot\nn_1=-\frac{2\cosh^2v}{(\sinh^2v+2)^2},
\]
i.e. $\mathrm{II}^{(1)}=-\mathrm{I}$, and the mean curvature with respect to $\nn_1$ is
\[
H_1=\frac{EN_1+GL_1-2FM_1}{2(EG-F^2)}=-1.
\]

For the second fundamental form with respect to $\nn_2$  we have:
\[
L_2=\X_{uu}\cdot\nn_2=0,\qquad M_2=\X_{uv}\cdot\nn_2=0,\qquad N_2=\X_{vv}\cdot\nn_2=0.
\]
Hence, the mean curvature with respect to $\nn_2$, i.e. the mean curvature of the surface in $S^3$, is
\[
H_2=\frac{EN_2+GL_2-2FM_2}{2(EG-F^2)}=0.
\]
The last equality shows that the surface is minimal in $S^3$. Moreover, it is totally geodesic.

\vskip 2mm
We can study $\X(u,v)$  as a surface in $\R^4$ following the theory developed in \cite{Ganchev2008} and \cite{Ganchev2010}. 
Let $c^k_{ij}$ denote the coefficients of the second fundamental form with respect to $\nn_k$,  i.e. $c^k_{11}=L_k$, $c^k_{12}=M_k$, $c^k_{22}=N_k$, $k=1,2$. We consider the functions
\[
\Delta_1=\begin{vmatrix}c^1_{11}&c^1_{12}\\ c^2_{11}&c^2_{12}\end{vmatrix},\qquad
\Delta_2=\begin{vmatrix}c^1_{11}&c^1_{22}\\ c^2_{11}&c^2_{22}\end{vmatrix},\qquad
\Delta_3=\begin{vmatrix}c^1_{12}&c^1_{22}\\ c^2_{12}&c^2_{22}\end{vmatrix},
\]
\[
L=\frac{2\Delta_1}{\sqrt{EG-F^2}},\qquad M=\frac{\Delta_2}{\sqrt{EG-F^2}},\qquad N=\frac{2\Delta_3}{\sqrt{EG-F^2}},
\]
and the invariants
\[
k=\frac{LN-M^2}{EG-F^2},\qquad \varkappa=\frac{EN+GL-2FM}{2(EG-F^2)}.
\]
Since $c^2_{ij}=0$ for all $i,j$, we get $\Delta_1=\Delta_2=\Delta_3=0$. Hence $L=M=N=0$ and $k=\varkappa=0$, i.e. the surface consists of inflection points. 
In the terminology of \cite{Ganchev2008} and \cite{Ganchev2010},
these points are also  called flat points, and a surface all of whose points are flat is contained in a hyperplane or
is a developable ruled surface; here the surface is contained in the hyperplane $x_2 = x_3$. 
In particular, $\varkappa=0$, which implies that the surface has flat normal connection  \cite{Ganchev2010}.

\noindent
\subsection{A minimal not totally geodesic example}

A minimal spherical coamoeba that is not totally geodesic can be obtained outside the class of conics and in this subsection we will consider a whole family of minimal spherical coamoebas that are not totally geodesic.

Let us consider the curve
\[
A(\theta)=
\begin{pmatrix}
\rho_1e^{im\theta} & -\rho_2e^{in\theta}\\
\rho_2e^{-in\theta} & \rho_1e^{-im\theta}
\end{pmatrix},
\]
where $\rho_1,\rho_2>0$ with $\rho_1^2+\rho_2^2=1$ and $m,n$ are real,
i.e. the curve is parametrized by
\[
z(\theta)=(\rho_1\cos m\theta,\ \rho_1\sin m\theta,\ \rho_2\cos n\theta,\ \rho_2\sin n\theta).
\]

It is the complexified orbit of a one-parameter subgroup of the maximal torus of
$SU(2)\times SU(2)$: $A(\theta)=D(a\theta)A(0)D(b\theta)$ with
$D(t)=\operatorname{diag}(e^{it},e^{-it})$, $m=a+b$, $n=a-b$. For $n=0$ it is a conic in a
real plane, and for $|m|=|n|$ it is a central conic whose coamoeba is a great
circle. 

For $mn \neq0$, $|m| \neq|n|$ it is not a conic (for integers $m,n$ it is the rational
curve obtained by putting $\lambda=e^{i\theta}$ --- if $m$ and $n$ are coprime, then the parametrization is injective and the degree of the curve is $2\, max(|m|,|n|)$). Let $\theta=u+iv$, then its spherical
coamoeba is
\begin{equation}
\mathbf{X}(u,v)=(\cos\psi\cos mu,\ \cos\psi\sin mu,\ \sin\psi\cos nu,\ \sin\psi\sin nu),
\end{equation}
where $\tan\psi(v)=\displaystyle{\frac{\rho_2\cosh nv}{\rho_1\cosh mv}}.$
This is an open strip of Lawson's ruled minimal surface \cite{Lawson1970}, defined by the parametrization
\[
\mathcal{M}_{\alpha}: l(x,y) = (\cos\alpha x\cos y,\ \sin\alpha x\cos y,\ \cos x\sin y,\ \sin x\sin y),
\qquad \alpha=m/n.
\]
H. B. Lawson proved that every ``ruled'' minimal surface in $S^3$ is
an open submanifold of one of the surfaces $\mathcal{M}_{\alpha}$ for some constant $\alpha >0$, where ``ruled'' means one-parameter
family of great circles in $S^3$. The surface $\mathcal{M}_1$ is
the Clifford torus, and it is the only surface
$\mathcal{M}_{\alpha}$ with constant Gauss curvature (see
\cite{Lawson1969}). For $\alpha \neq 1$ these surfaces
$\mathcal{M}_{\alpha}$  are called  \textit{Lawson tori} \cite{KutevMilousheva2010}. They are minimal and not totally geodesic, with Gauss curvature 
\[
K=1-\frac{\alpha^2}{(\alpha^2\cos^2\psi+\sin^2\psi)^2}.
\]
Moreover, when  $\alpha \neq 1$ we have $K<1$ and $K \neq const$.

\section{The spherical coamoeba of a general conic curve in $SL_2(\C)$}\label{sec:general}

\noindent
Let $\mathcal{C}=Q\cap H_a\cap H_b$ be a general conic curve, where $H_a:\mathbf a\cdot z=1$ and $H_b:\mathbf b\cdot z=1$ (see Section~\ref{sec:quadric}). The intersection $H_a\cap H_b$ is a $2$-plane
\[
\Pi:\ z=p+s\,e_1+t\,e_2,\qquad s,t\in\C,
\]
where $p$ is a particular solution of $\mathbf a\cdot p=\mathbf b\cdot p=1$, and $e_1,e_2$ is a basis of the direction plane $\{x\in\C^4:\ \mathbf a\cdot x=\mathbf b\cdot x=0\}$ of $\Pi$. Substituting into $Q$, we get
\[
p\cdot p+2s\,(p\cdot e_1)+2t\,(p\cdot e_2)+s^2\,(e_1\cdot e_1)+2st\,(e_1\cdot e_2)+t^2\,(e_2\cdot e_2)=1.
\]
We assume that the restriction of the scalar product to the direction plane of $\Pi$ is nondegenerate. Then $e_1,e_2$ can be chosen to be an isotropic basis:
\[
e_1\cdot e_1=e_2\cdot e_2=0,\qquad e_1\cdot e_2=1.
\]
Denoting $\alpha=p\cdot e_1$ and $\beta=p\cdot e_2$, the equation becomes $2st+2s\alpha+2t\beta=1-p\cdot p$, i.e.
\[
2(s+\beta)(t+\alpha)=1-p\cdot p+2\alpha\beta.
\]
Setting $s'=s+\beta$ and $t'=t+\alpha$, we get $s't'=\kappa$, where
\[
\kappa=\tfrac12\left(1-p\cdot p+2\alpha\beta\right).
\]
If $\kappa\neq0$, there exists $\theta\in\C$ such that
\[
s'=\sqrt\kappa\,e^{i\theta},\qquad t'=\sqrt\kappa\,e^{-i\theta},
\]
where $\sqrt\kappa$ is a fixed branch of the complex square root. The choice of the branch does not matter, since replacing $\sqrt\kappa$ by $-\sqrt\kappa$ amounts to replacing $\theta$ by $\theta+\pi$. Consequently, the conic curve is parametrized by
\[
\mathcal{C}:\ z(\theta)=z^*+\sqrt\kappa\,\big(e^{i\theta}e_1+e^{-i\theta}e_2\big),\qquad\theta\in\C,
\]
where
\[
z^*=p-\beta e_1-\alpha e_2
\]
is the ``center''  of the conic curve.

\vskip 2mm
\noindent
\textbf{Remark 1}: If we normalize the isotropic basis by $e_1\cdot e_2=-1$ instead, then with $s'=s-\beta$ and $t'=t-\alpha$ we obtain the same form of the parametrization, with $z^*=p+\beta e_1+\alpha e_2$ and $\kappa=\tfrac12\,(p\cdot p-1)+\alpha\beta$.

\vskip 2mm
\noindent
\textbf{Remark 2}: The above assumptions exclude degenerate cases. If $\kappa=0$, the conic splits into the two lines $s'=0$ and $t'=0$. If the restriction of the scalar product to the direction plane is degenerate, an isotropic basis with $e_1\cdot e_2=1$ does not exist. For example, for $H_a:\ z_1+iz_2=1$ and $H_b:\ z_1+iz_2+z_3=1$ we get
\[
\mathcal{C}=\Big\{\big(s,\ 1-\tfrac{s^2}{2},\ -\tfrac{i s^2}{2},\ 0\big):\ s\in\C\Big\},
\]
which is isomorphic to $\C$, while every curve parametrized as above is isomorphic to $\C^*$.

\vskip 3mm
Now, we will find the real part of $z(\theta)$. 
Let $\theta=u+iv$, so that $e^{i\theta}=e^{-v}(\cos u+i\sin u)$ and $e^{-i\theta}=e^{v}(\cos u-i\sin u)$. We write
\[
z^*=c+i\tilde c,\qquad \sqrt\kappa=\rho_0\,e^{i\varphi},\qquad e_1=a_1+ib_1,\qquad e_2=a_2+ib_2,
\]
where $c,\tilde c,a_1,b_1,a_2,b_2\in\R^4$, $\rho_0=|\sqrt\kappa|$ and $\varphi=\arg\sqrt\kappa$. Then
\[
e^{i\theta}e_1=e^{-v}(\cos u\,a_1-\sin u\,b_1)+i\,e^{-v}(\cos u\,b_1+\sin u\,a_1),
\]
\[
e^{-i\theta}e_2=e^{v}(\cos u\,a_2+\sin u\,b_2)+i\,e^{v}(-\sin u\,a_2+\cos u\,b_2).
\]
After calculations we get
\[
\operatorname{Re}\Big(\sqrt\kappa\,\big(e^{i\theta}e_1+e^{-i\theta}e_2\big)\Big)=\cos u\,\big(e^{-v}E_1+e^{v}E_2\big)+\sin u\,\big(-e^{-v}F_1+e^{v}F_2\big),
\]
where
\[
E_1=\rho_0(\cos\varphi\,a_1-\sin\varphi\,b_1),\qquad F_1=\rho_0(\cos\varphi\,b_1+\sin\varphi\,a_1),
\]
\[
E_2=\rho_0(\cos\varphi\,a_2-\sin\varphi\,b_2),\qquad F_2=\rho_0(\cos\varphi\,b_2+\sin\varphi\,a_2)
\]
are constant real vectors, determined by the choice of $p$, $e_1$ and $e_2$. Finally, the real part of $z(\theta)$ is
\[
Y(u,v)=\operatorname{Re}z(\theta)=c+\cos u\,\big(e^{-v}E_1+e^{v}E_2\big)+\sin u\,\big(-e^{-v}F_1+e^{v}F_2\big).
\]
Since $Y(u,v)$ is not on $S^3$, we normalize it and obtain the following parametrization of the spherical coamoeba of $\mathcal{C}$ (see Section~\ref{sec:quadric}):
\[
\X(u,v)=\frac{Y(u,v)}{r},\qquad r=\|Y(u,v)\|.
\]

\vskip 2mm
We will find the tangent vector fields of the surface $\X(u,v)$.
Since $E_1,E_2,F_1,F_2$ do not depend on $u$ and $v$, differentiating $Y$ gives:
\[
Y_u=-\sin u\,\big(e^{-v}E_1+e^{v}E_2\big)+\cos u\,\big(-e^{-v}F_1+e^{v}F_2\big),
\]
\[
Y_v=\cos u\,\big(-e^{-v}E_1+e^{v}E_2\big)+\sin u\,\big(e^{-v}F_1+e^{v}F_2\big).
\]
Moreover, $Y\cdot Y_u=r\,r_u$ and $Y\cdot Y_v=r\,r_v$. The tangent vector fields of $\X(u,v)$ are:
\[
\X_u=\frac1r\Big(Y_u-\frac{Y\cdot Y_u}{r^2}\,Y\Big),\qquad
\X_v=\frac1r\Big(Y_v-\frac{Y\cdot Y_v}{r^2}\,Y\Big).
\]
Obviously, $\X\cdot\X_u=\X\cdot\X_v=0$, since $\X\cdot\X=1$.

\vskip 2mm
Let us write $z(\theta)$ in the form $z(\theta)=z^*+w(\theta)$, where
\[
w(\theta)=\sqrt\kappa\,\big(e^{i\theta}e_1+e^{-i\theta}e_2\big).
\]
Then
\[
w'(\theta)=i\sqrt\kappa\,\big(e^{i\theta}e_1-e^{-i\theta}e_2\big),\qquad w''(\theta)=-\sqrt\kappa\,\big(e^{i\theta}e_1+e^{-i\theta}e_2\big)=-w(\theta).
\]
Since $w$ is holomorphic and $Y=c+\operatorname{Re}w$, we have
\[
Y_u=\operatorname{Re}w',\qquad Y_v=-\operatorname{Im}w',
\]
which can also be verified directly using the formulas for $Y_u$ and $Y_v$ above. Hence
\[
Y_{uu}=\operatorname{Re}w''=c-Y,\qquad Y_{uv}=-\operatorname{Im}w''=\operatorname{Im}w,\qquad Y_{vv}=-\operatorname{Re}w''=Y-c.
\]
In particular, $Y_{uu}+Y_{vv}=0$, i.e. $Y(u,v)$ is harmonic.

\vskip 2mm
We consider the following normal vector fields:
$$\nn_1=\X(u,v), \qquad \nn_2=\frac{Y\times Y_u\times Y_v}{\|Y\times Y_u\times Y_v\|}.$$ 
Let us note again that $\nn_1$ is the radial normal, which is normal to the sphere $S^3$, and $\nn_2$ is the unit normal within $S^3$, which is tangent to $S^3$ and normal to the surface.

In the above formula,  $Y\times Y_u\times Y_v$ is the generalized cross product in $\R^4$, defined by
\[
(Y\times Y_u\times Y_v)_k=(-1)^k\det M_k,\qquad k=0,1,2,3,
\]
where $M_k$ is the $3\times3$ matrix obtained by deleting the $k$-th column of the matrix
\[
\begin{pmatrix}
Y_0&Y_1&Y_2&Y_3\\
(Y_u)_0&(Y_u)_1&(Y_u)_2&(Y_u)_3\\
(Y_v)_0&(Y_v)_1&(Y_v)_2&(Y_v)_3
\end{pmatrix}.
\]
Thus $\{\nn_1,\nn_2\}$ is an orthonormal frame field of the normal bundle of the surface in $\R^4$.

\vskip 2mm
The coefficients of the first fundamental form of $X(u,v)$ are given below:
\[
E=X_u\cdot X_u=\frac{Y_u\cdot Y_u}{r^2}-\frac{(Y\cdot Y_u)^2}{r^4},
\]
\[
F=X_u\cdot X_v=\frac{Y_u\cdot Y_v}{r^2}-\frac{(Y\cdot Y_u)(Y\cdot Y_v)}{r^4},
\]
\[
G=X_v\cdot X_v=\frac{Y_v\cdot Y_v}{r^2}-\frac{(Y\cdot Y_v)^2}{r^4}.
\]
In general, these coefficients cannot be expressed more explicitly, since they depend on the scalar products of the vectors $a_1,b_1,a_2,b_2\in\R^4$. But we can calculate the second 
fundamental forms with respect to $\nn_1$ and $\nn_2$.

Since $\nn_1=\X$ and $\X\cdot\X=1$, we have $\X\cdot\X_u=\X\cdot\X_v=0$, and differentiating once more we get $\X_{ij}\cdot\X=-\X_i\cdot\X_j$, $i,j=1,2$. Hence
\[
L_1=\X_{uu}\cdot\nn_1 =-E,\qquad M_1=\X_{uv}\cdot\nn_1 =-F,\qquad N_1=\X_{vv}\cdot\nn_1 =-G,
\]
which imply that  $\mathrm{II}^{(1)}=-\mathrm{I}$, i.e. the shape operator with respect to $\nn_1$ is $-\mathrm{Id}$, and the mean curvature with respect to $\nn_1$ is
\[
H_1=\frac{EN_1+GL_1-2FM_1}{2(EG-F^2)}=-1.
\]

Similarly, we calculate the second fundamental form with respect to $\nn_2$.
Differentiating $\X=Y/r$ twice, we see that the vectors $\X_{uu}-\tfrac1r\,Y_{uu}$, $\X_{uv}-\tfrac1r\,Y_{uv}$ and $\X_{vv}-\tfrac1r\,Y_{vv}$ belong to $\operatorname{span}\{Y,Y_u,Y_v\}$. Since $\nn_2\perp  \operatorname{span}\{Y,Y_u,Y_v\}$, using the second derivatives of $Y$ we obtain:
\[
L_2=\X_{uu}\cdot\nn_2=\tfrac1r\,Y_{uu}\cdot\nn_2=\frac{c\cdot\nn_2}{r},
\]
\[
M_2=\X_{uv}\cdot\nn_2=\tfrac1r\,Y_{uv}\cdot\nn_2=\frac{\operatorname{Im}w\cdot\nn_2}{r},
\]
\[
N_2=\X_{vv}\cdot\nn_2=\tfrac1r\,Y_{vv}\cdot\nn_2=-\frac{c\cdot\nn_2}{r}.
\]
Consequently,
\[
L_2+N_2=0.
\]

The mean curvature with respect to $\nn_2$ is:
\[
H_2=\frac{EN_2+GL_2-2FM_2}{2(EG-F^2)}=\frac{(G-E)L_2-2FM_2}{2(EG-F^2)}.
\]
Hence, the surface is minimal in $S^3$ if and only if
\[
(G-E)L_2=2FM_2.
\]

This condition fails in general. An example of a non-minimal surface generated by the conic curve $\mathcal{C}=Q\cap H_a\cap H_b$, where $H_a:\ z_0+iz_2=1$, $H_b:\ iz_0+z_3=1$, is given in Section \ref{sec:non-minimal}. 
So, in general, the spherical coamoeba of a conic curve is not a minimal surface in $S^3$.

\vskip 2mm
Now, we will calculate the Gauss curvature. Recall that the general Gauss equation reads
\[
\langle R(x,y)y,x\rangle=\langle\widetilde R(x,y)y,x\rangle+\langle\sigma(x,x),\sigma(y,y)\rangle-\langle\sigma(x,y),\sigma(x,y)\rangle,
\]
where $R$ is the curvature tensor of the surface,  $\widetilde R$ is the curvature tensor of the ambient space, $\sigma$ is the second fundamental tensor, and $\{x,y\}$ is an arbitrary orthonormal tangent frame field of the surface.
From the Gauss equation for a surface in $S^3\subset\R^4$ we get
\[
K=1+\frac{\det\mathrm{II}^{(2)}}{\det\mathrm{I}}=1+\frac{L_2N_2-M_2^2}{EG-F^2}=1-\frac{L_2^2+M_2^2}{EG-F^2},
\]
where $1$ is the curvature of $S^3$ and $K$ is the intrinsic Gauss curvature of the surface. 
Since $EG-F^2>0$ and $L_2^2+M_2^2\ge0$, we obtain the following result.

\vskip 3mm
\begin{prop}
Let $\mathcal{C}$ be a conic curve in $SL_2(\C)$ satisfying the above assumptions. Then its spherical coamoeba is a surface of Gauss curvature $K\le1$ at every regular point.   
\end{prop}
\vskip 3mm

We will prove the following general result.

\vskip 5mm

\begin{thm}
Let $\mathbf{c}$ be a holomorphic curve in  $SL_2(\mathbb{C})$ such that
the restriction of the projection $\varkappa^\circ: SL_2(\C)\to SU(2)\cong S^3$ to $\mathbf{c}$  is an immersion. Then its spherical coamoeba $\varkappa^\circ(\mathbf{c})\subset S^3$ is a surface of Gaussian curvature
$K\le 1$ at every point. Moreover, the Gauss curvature is $K=1$ at a given point if and only if the second
fundamental form with respect to $\mathbf{n}_2$ vanishes at this point.
\end{thm}

\begin{proof}
Let $z=z(\theta)\in\mathbb{C}^4$ be a local parametrization of the curve $\mathbf{c}$, where $z$ is holomorphic in $\theta$ and $z\cdot z=1$, and let $\theta=u+iv$. By the arguments in Section~3,  the
projection is $\varkappa^\circ(z)=\operatorname{Re}z/|\operatorname{Re}z|$,
and $|\operatorname{Re}z|^2=1+|\operatorname{Im}z|^2\ge 1$. Hence, setting
$Y=\operatorname{Re}z$ and $r=\|Y\|\ge 1$, the spherical coamoeba is
parametrized by
\[
  \mathbf{X}(u,v)=\frac{Y(u,v)}{r},\qquad r=\|Y\|.
\]

Since $z$ is holomorphic, $\partial z/\partial\bar\theta=0$, so
$Y=\tfrac12(z+\bar z)$ satisfies $Y_{\theta\bar\theta}=0$, which is equivalent to 
\[
  Y_{uu}+Y_{vv}=0,
\]
i.e. $Y$ is harmonic (one can check directly that
$Y_{uu}=\operatorname{Re}z''$ and $Y_{vv}=-\operatorname{Re}z''$).

As in the case of a conic curve, we can consider the normal vector fields  $\mathbf{n}_1=\mathbf{X}$ and
$\mathbf{n}_2=\dfrac{Y\times Y_u\times Y_v}{\|Y\times Y_u\times Y_v\|}$.
Since $\mathbf{X}_u$ and $\mathbf{X}_v$ lie in
$\operatorname{span}\{Y,Y_u,Y_v\}$, this $3$-space equals
$\operatorname{span}\{\mathbf{X},\mathbf{X}_u,\mathbf{X}_v\}$, and therefore
$\mathbf{n}_2\perp \operatorname{span}\{Y,Y_u,Y_v\}$. Differentiating $\mathbf{X}=Y/r$ twice and
discarding the terms proportional to $Y,Y_u,Y_v$ upon contraction with
$\mathbf{n}_2$ gives
\[
L_2=\X_{uu}\cdot\nn_2=\tfrac1r\,Y_{uu}\cdot\nn_2,
\]
\[
M_2=\X_{uv}\cdot\nn_2=\tfrac1r\,Y_{uv}\cdot\nn_2,
\]
\[
N_2=\X_{vv}\cdot\nn_2=\tfrac1r\,Y_{vv}\cdot\nn_2.
\]
By harmonicity $Y_{vv}=-Y_{uu}$, hence
\[
  N_2=-L_2 .
\]

Finally, $\mathbf{X}$ is a surface in $S^3\subset\mathbb{R}^4$, for which the Gauss equation reads
\[
  K=1+\frac{L_2N_2-M_2^2}{EG-F^2}
   =1-\frac{L_2^2+M_2^2}{EG-F^2}.
\]
Since $EG-F^2>0$ and $L_2^2+M_2^2\ge 0$, we obtain $K\le 1$, with equality
at a point if and only if $L_2=M_2=0$ at this point.

\end{proof}

\begin{cor}
    A spherical coamoeba has $K \equiv 1$ if and only if it is an open part of a great 2-sphere.
\end{cor}

\vskip 2mm
If we consider $X(u,v)$ as a surface in $\R^4$, with the notation of Section~\ref{sec:example0}, we have
\[
c^1_{11}=-E,\quad c^1_{12}=-F,\quad c^1_{22}=-G,\qquad c^2_{11}=L_2,\quad c^2_{12}=M_2,\quad c^2_{22}=-L_2.
\]
Hence, we get the functions
\[
\Delta_1=FL_2-EM_2,\qquad \Delta_2=(E+G)L_2,\qquad \Delta_3=FL_2+GM_2,
\]
\[
L=\frac{2(FL_2-EM_2)}{\sqrt{EG-F^2}},\qquad M=\frac{(E+G)L_2}{\sqrt{EG-F^2}},\qquad N=\frac{2(FL_2+GM_2)}{\sqrt{EG-F^2}},
\]
and therefore
\[
\varkappa=\frac{EN+GL-2FM}{2(EG-F^2)}=0,
\]
i.e. the surface has flat normal connection in $\R^4$.

\section{An example of a non-minimal spherical coamoeba of a conic curve} \label{sec:non-minimal}

Let us consider the conic curve
$\mathcal{C}=Q\cap H_a\cap H_b$ determined by
\[
  H_a:\ z_0 + i\,z_2=1,\qquad H_b:\ i\,z_0 + z_3=1, \qquad Q:\ z_0^2+z_1^2+z_2^2+z_3^2=1.
\]

\vskip 3mm

Let $\mathbf a=(1,0,i,0)$ and $\mathbf b=(i,0,0,1)$ be the hyperplane normals and $\mathbf a\cdot z=\displaystyle{\sum_{j=0}^3 a_jz_j}$ be the scalar product.
Then, the hyperplanes are determined by: 
\[
H_a:\mathbf a\cdot z=1, \qquad H_b:\mathbf b\cdot z=1.
\]

We need a fixed point $p=(p_0,p_1,p_2,p_3)$ of the intersection  $H_a \bigcap H_b$, i.e. the coordinates of $p$ satisfy the conditions
 $p_0+ip_2=1$ and $ip_0+p_3=1$. Choosing
$p_1=p_2=0$, we get $p_0=1$, $p_3=1-i$ and the fixed point is
\[
  p=(1,0,0,1-i)\,,\qquad \mathbf a\cdot p=1,\ \ \mathbf b\cdot p=1.
\]

\vskip 3mm
We choose the following  basis $v_1, v_2 \in \{\mathbf a,\mathbf b\}^{\bot}$: 
\[
  v_1=(0,1,0,0),\qquad v_2=(-i,0,1,-1).
\]
Direct computations show that   $v_1\cdot v_1=1$, $v_2\cdot v_2=1$, $v_1\cdot v_2=0$.

An isotropic direction $e=xv_1+yv_2$ requires $e\cdot e=x^2+y^2=0$, i.e.
$x=\pm i\,y$. Choosing $y=1$, $x=\pm i$, after  normalization we obtain the  isotropic basis $\{e_1, e_2\}$ given by
\[
  e_1=\tfrac1{\sqrt2}(-i,\,i,\,1,\,-1),\qquad
         e_2=\tfrac1{\sqrt2}(-i,\,-i,\,1,\,-1),
\]
with $e_1\cdot e_1=0$, $e_2\cdot e_2=0$ and $e_1\cdot e_2=1$.

\vskip 3mm
Now, we calculate  $\alpha=p\cdot e_1$ and $\beta=p\cdot e_2$:
\[
  \alpha=-\tfrac1{\sqrt2},\qquad   \beta=-\tfrac1{\sqrt2},
\]
\[
  p\cdot p=1+(1-i)^2=1-2i.
\]
Hence, using $\kappa=\tfrac12(1-p\cdot p+2\alpha\beta)$ we get 
\[
\kappa=i + \tfrac12\,.
\]
Consequently, the center is $z^*=p-\alpha e_2-\beta e_1=p+\tfrac1{\sqrt2}(e_1+e_2) = (1-i,\,0,\,1,\,-i)\,$. 

Now, we consider the curve:
\[
 \mathcal{C}: z(\theta) = z^* + \sqrt{\kappa} ( e^{i\theta}e_1+e^{-i\theta}e_2).
\]

We calculate 
\[
  e^{i\theta}e_1+e^{-i\theta}e_2=\sqrt2\,\big(-i\cos\theta,\,-\sin\theta,\,
  \cos\theta,\,-\cos\theta\big).
\]
Hence, we obtain:
\[
  z(\theta)=(1-i,0,1,-i)+\sqrt{2i+1}\big(-i\cos\theta,\,-\sin\theta,\,
  \cos\theta,\,-\cos\theta\big)\,.
\]

\vskip 2mm
Now, we will find the real part of $z(\theta)$.
Let $\theta=u+iv$. We use that 
$\cos\theta=\cos u\cosh v-i\sin u\sinh v$,
$\sin\theta=\sin u\cosh v+i\cos u\sinh v$. 
After calculations we get:
\[
Y(u,v)=\begin{pmatrix}
    1-\mu_1\sin u\sinh v+\mu_2\cos u\cosh v\\[2pt]
    -\mu_1\sin u\cosh v+\mu_2\cos u\sinh v\\[2pt]
    1+\mu_1\cos u\cosh v+\mu_2\sin u\sinh v\\[2pt]
    -\mu_1\cos u\cosh v-\mu_2\sin u\sinh v
  \end{pmatrix},
\]
where $\mu_1=\sqrt{\frac{\sqrt{5}+1}{2}}$ and $\mu_2=\sqrt{\frac{\sqrt{5}-1}{2}}$.

We need to  find $r^2= \|Y(u,v)\|^2$. Direct computations give us: 
\[
r^2=\tfrac52+\sqrt5\cosh2v+\tfrac{\sqrt5}{2}\cos2u+2\sqrt{\sqrt{5}+2}\cos u\cosh v-2\sqrt{\sqrt{5}-2}\sin u\sinh v.
\]
After normalization we obtain the following parametrization of $\X(u,v)=Y(u,v)/r$, where $r=\sqrt{r^2}$:
\[
X(u,v)= \frac{1}{r}\begin{pmatrix}
    1-\mu_1\sin u\sinh v+\mu_2\cos u\cosh v\\[2pt]
    -\mu_1\sin u\cosh v+\mu_2\cos u\sinh v\\[2pt]
    1+\mu_1\cos u\cosh v+\mu_2\sin u\sinh v\\[2pt]
    -\mu_1\cos u\cosh v-\mu_2\sin u\sinh v
  \end{pmatrix}.
\]

Differentiating $Y(u,v)$ with respect to $u$ and $v$, respectively, we obtain the tangent vector fields of $Y(u,v)$:
\[
  Y_u=\begin{pmatrix}
    -\mu_1\cos u\sinh v-\mu_2\sin u\cosh v\\
    -\mu_1\cos u\cosh v-\mu_2\sin u\sinh v\\
    -\mu_1\sin u\cosh v+\mu_2\cos u\sinh v\\
    \ \ \mu_1\sin u\cosh v-\mu_2\cos u\sinh v
  \end{pmatrix},\quad
  Y_v=\begin{pmatrix}
    -\mu_1\sin u\cosh v+\mu_2\cos u\sinh v\\
    -\mu_1\sin u\sinh v+\mu_2\cos u\cosh v\\
    \ \ \mu_1\cos u\sinh v+\mu_2\sin u\cosh v\\
    -\mu_1\cos u\sinh v-\mu_2\sin u\cosh v
  \end{pmatrix}.
\]
The scalar products are
\[
Y\cdot Y_u=-\tfrac{\sqrt5}{2}\sin2u-k_1\sin u\cosh v-k_2\cos u\sinh v,
\]
\[
Y\cdot Y_v=\sqrt5\sinh2v+k_1\cos u\sinh v-k_2\sin u\cosh v,
\]
where $k_1=\sqrt{\sqrt{5}+2}$, $k_2=\sqrt{\sqrt{5}-2}$.

The tangent vector fields of $\X(u,v)$ are: 
\[
\X_u=\frac1r\Big(Y_u-\frac{Y\cdot Y_u}{r^2}\,Y\Big),\qquad
  \X_v=\frac1r\Big(Y_v-\frac{Y\cdot Y_v}{r^2}\,Y\Big).
\]

To calculate the coefficients of the first fundamental form of $X(u,v)$, first 
we calculate the coefficients of $Y(u,v)$:
\[
E_Y=\sqrt5\cosh2v-\tfrac{\sqrt5}{2}\cos2u+\tfrac12,\qquad 
F_Y=-1, \qquad G_Y=\sqrt5\cosh2v-\tfrac{\sqrt5}{2}\cos2u-\tfrac12.
\]
Then we calculate:
\[
E=\frac{E_Y\,r^2-(Y\cdot Y_u)^2}{r^4},\qquad
  F=\frac{-\,r^2-(Y\cdot Y_u)(Y\cdot Y_v)}{r^4},\qquad
  G=\frac{G_Y\,r^2-(Y\cdot Y_v)^2}{r^4}.
\]
After calculations  we get:
\[
  E=\frac{\big(\sqrt5\cosh2v-\tfrac{\sqrt5}{2}\cos2u+\tfrac12\big)\,r^2
    -\big(\tfrac{\sqrt5}{2}\sin2u+k_1\sin u\cosh v+k_2\cos u\sinh v\big)^2}{r^4},
\]
\[
  F=\frac{-\,r^2+\big(\tfrac{\sqrt5}{2}\sin2u+k_1\sin u\cosh v+k_2\cos u\sinh v\big)
    \big(\sqrt5\sinh2v+k_1\cos u\sinh v-k_2\sin u\cosh v\big)}{r^4},
\]
\[
  G=\frac{\big(\sqrt5\cosh2v-\tfrac{\sqrt5}{2}\cos2u-\tfrac12\big)\,r^2
    -\big(\sqrt5\sinh2v+k_1\cos u\sinh v-k_2\sin u\cosh v\big)^2}{r^4}.
\]

Obviously, $F(u,v)$ does not vanish identically, e.g. $F(\pi/2, 0) = -(7+\sqrt{5})/(15+5\sqrt{5})\neq 0$; hence the parametric net $(u,v)$ is not orthogonal.

\vskip 2mm

\vskip 2mm
As in the previous section, we consider the following normal vector fields:
$$\nn_1=\X(u,v), \qquad \nn_2=\frac{Y\times Y_u\times Y_v}{\|Y\times Y_u\times Y_v\|}.$$ 
After computing the signed $3\times 3$ minors and denoting for simplicity $Y\times Y_u\times Y_v = \sqrt{5} \Nt$, we obtain the vector fields:
\[
\Nt=\begin{pmatrix}
    -\tfrac12\sinh2v\\[3pt]
    \tfrac12(\cosh2v-\cos2u)\\[3pt]
    \mu_1\sin u\cosh v+\mu_2\cos u\sinh v +\tfrac12\sinh 2v\\[3pt]
    \mu_1\sin u\cosh v+\mu_2\cos u\sinh v +\tfrac12\sinh 2v+\tfrac12\sin2u
  \end{pmatrix},\qquad \nn_2=\frac{\Nt}{\|\Nt\|}.
\]
Obviously,  the normal $\nn_2(u,v)$ is not constant.

Let us find  the second derivatives of $Y$.
By direct calculations,
\[
  Y_{uu}=\begin{pmatrix}
    \mu_1\sin u\sinh v-\mu_2\cos u\cosh v\\
    \mu_1\sin u\cosh v-\mu_2\cos u\sinh v\\
    -\mu_1\cos u\cosh v-\mu_2\sin u\sinh v\\
    \ \ \mu_1\cos u\cosh v+\mu_2\sin u\sinh v
  \end{pmatrix},
\]

\[
  Y_{uv}=\begin{pmatrix}
    -\mu_1\cos u\cosh v-\mu_2\sin u\sinh v\\
    -\mu_1\cos u\sinh v-\mu_2\sin u\cosh v\\
    -\mu_1\sin u\sinh v+\mu_2\cos u\cosh v\\
    \ \ \mu_1\sin u\sinh v-\mu_2\cos u\cosh v
  \end{pmatrix},
\]

\[
Y_{vv}=-Y_{uu}.
\]

Now, we will find the second fundamental form with respect to $\nn_1$ and $\nn_2$. Since 
 $\nn_1(u,v)=\X(u,v)$, $\X(u,v) \subset S^3$, we have
\[
  \mathrm{II}^{(1)}=-\mathrm{I},\qquad H_1 =-1.
\]

For the second fundamental form with respect to  $\nn_2$ we use that, since $\nn_2\perp Y, Y_u, Y_v$, we have:
\[
  L_2=\X_{uu}\cdot\nn_2 = \tfrac1r \,Y_{uu}\cdot\nn_2,
	\]
\[
  M_2=\X_{uv}\cdot\nn_2 = \tfrac1r \,Y_{uv}\cdot\nn_2,
	\]
\[
  N_2=\X_{vv}\cdot\nn_2 = \tfrac1r \,Y_{vv}\cdot\nn_2.
\]
Keeping in mind the second derivatives of $Y$, we obtain:
\[
L_2=\frac{1}{r\,\|\Nt\|}\left(\mu_1\sin u\cosh v+\mu_2\cos u\sinh v\right),
\]
\[
M_2=\frac{1}{r\,\|\Nt\|}\left(\mu_1\cos u\sinh v-\mu_2\sin u\cosh v\right),
\]
\[
N_2=\frac{1}{r\,\|\Nt\|}\left(-\mu_1\sin u\cosh v-\mu_2\cos u\sinh v\right).
\]
Note that $L_2 = -N_2$. 

The norm of $\Nt$ is expressed as follows:
\[
\begin{array}{ll}
\|\Nt\|^2= & 2\left(\mu_1\sin u\cosh v+\mu_2\cos u\sinh v\right)^2+\left(\mu_1\sin u\cosh v+\mu_2\cos u\sinh v\right)\big(2\sinh2v+\sin2u\big) \\
    &+\tfrac12\big(\cosh4v+\sinh2v\sin2u-\cosh2v\cos2u\big).
		\end{array}
\]
Moreover, we have:
\[
  L_2^2+M_2^2=\frac{1}{r^2\|\Nt\|^2}\tfrac{\sqrt5}{2}(\cosh2v-\cos2u).
\]
We also obtain the identity
\[
EG-F^2=\frac{5\,\|\Nt\|^2}{r^6}.
\]

Substituting the above expressions of $L_2^2+M_2^2$ and
$EG-F^2$ into the formula $K=1-\dfrac{L_2^2+M_2^2}{EG-F^2}$, we get the Gauss curvature of the surface:
\[
 K=1-\frac{r^4\,(\cosh2v-\cos2u)}{2\sqrt5\;\|\Nt\|^4}.
\]

Consequently $K$ is non-constant, and $K < 1$ at every regular point. Indeed, $\cosh2v-\cos2u = 2(\sin^2 u+\sinh^2 v)$ vanishes only for $v = 0, \, u \in \pi \mathbb{Z}$, i.e. at the two points $\theta = 0$ and $\theta = \pi$
of $\mathcal{C}$. These are exactly the zeros of $\Nt$, i.e. the points at which the restriction of $\varkappa^\circ$ to $\mathcal{C}$
fails to be an immersion.

\vskip 2mm

The mean curvature with respect to $\nn_2$ is calculated by the formula 
\[
H_2=\frac{(G-E)L_2-2FM_2}{2(EG-F^2)}.
\]

Let us note that the sign of $H_2$ depends on the orientation of $\nn_2$.

\vskip 2mm
Using the coefficients of the first and second fundamental forms given above, we get the following expression:
\[
H_2=\frac{r}{10\,\|\Nt\|^3}\left((\Phi^2-\Psi^2-r^2)\,T
     +2(r^2+\Phi\Psi)\,U\right),
\]
where 
\[
\Phi = Y\cdot Y_u=-\tfrac{\sqrt5}{2}\sin2u-k_1\sin u\cosh v-k_2\cos u\sinh v,
\]
\[
\Psi = Y\cdot Y_v=\sqrt5\sinh2v+k_1\cos u\sinh v-k_2\sin u\cosh v,
\]
\[
T=  \mu_1\sin u\cosh v+\mu_2\cos u\sinh v,
\]
\[
U=  \mu_1\cos u\sinh v-\mu_2\sin u\cosh v.
\]

Obviously,  $H_2\not\equiv0$. For instance, at 
$(u,v) = (\frac{\pi}{2}, 0)$ we have $T = \mu_1, \, U = -\mu_2, \, \Phi = -k_1, \, \Psi = -k_2$, $r^2=\frac{1}{2}(5+\sqrt{5})$
 and $\|\Nt\|^2 = 2 + \sqrt{5}$, so that
$$H_2(\frac{\pi}{2}, 0) = \frac{r\left(\frac{1}{2}(3-\sqrt{5})\mu_1 -(7+\sqrt{5})\mu_2\right)}{10(2+\sqrt{5})^{\frac{3}{2}}} \approx -0,148 \neq 0.$$
Hence, the surface is not minimal.

\section{Conclusion}
The above derivations present the first steps of our study of differential-geometric properties of coamoebas of holomorphic curves. In particular, the inequality on Gauss curvature is expected to be a piece of a finite set of necessary and sufficient conditions for a surface in $S^3$ to be a spherical coamoeba. A more special question of this type for null holomorphic curves was asked by Small \cite{Small1994} and answered by Mart\'in, Umehara and Yamada \cite{MartinUmeharaYamada2009}. Using such a criterion it may be possible to classify spherical coamoebas which have a given constant mean curvature.

A question we are going to explore is what changes if the metric on $S^3$ and the almost complex structure on $SL_2(\mathbb{C})$ are being deformed. For instance, one may consider Berger metrics which interpolate between the two types of fibers in non-Abelian phase tropicalization. One such fiber is the central one in the case of curves -- these are the spherical coamoebas. The other type is that of generic fiber for phase tropicalization of complex surfaces in $SL_2(\mathbb{C}).$ 

The term coamoeba was coined by Passare in \cite{Passare2004}, which originally referred to the images of subvarieties of complex algebraic torus under the map sending every coordinate to its phase. This map is harmonic conjugate to the map taking logarithms of absolute values of each coordinate. Images under this map are called amoebas. This notion was introduced ten years before coamoebas by Gelfand, Kapranov and Zelevinsky \cite{GelfandKapranovZelevinsky1994} in the context of study of discriminants.

The complex-geometric approach of tropicalization involves taking limits of amoebas of families of subvarieties and results in tropical varieties, piecewise linear polyhedral complexes which retain substantial amount of information about the space of complex points of a variety near the tropical limit. For instance, one can restore Hodge numbers of individual varieties, and solve enumerative questions. One of the origins of such approach to study algebraic geometry through degeneration and polyhedral structures is Viro's combinatorial patchworking \cite{Viro1984}, which we now can call Abelian real phase tropicalization.

To restore the topology of complex variety from its tropicalization, one needs to put a phase over every point. What it means is that putting over every point of a smooth tropical hypersurface a coamoeba of a zero locus of corresponding initial ideal results in a topological manifold homeomorphic to the complex variety of a given toric degree -- this originality was a question by Viro, answered by Kerr and Zharkov \cite{KerrZharkov2018} (see also a parallel work by Kim and Nisse \cite{KimNisse2021}).

What was initiated by Grigory Mikhalkin and the second author \cite{MikhalkinShkolnikov2022} is the study of tropical limits where one replaces the complex algebraic torus, now seen as a complex Abelian group with a compact real form, by a non-Abelian group. The visible progress by now has been made in the works with Peter Petrov \cite{PetrovShkolnikovCRABS2024,PetrovShkolnikovGokova2024}, where it was shown that it is essential to restore the phase, i.e. include some spherical coemoeba information, in order to have a meaningful picture for $SL_2(\mathbb{C})$ tropicalization of surfaces, and in the work with Andrei Bengu\,s-Lasnier the corresponding phase tropical sets were completely described for non-Archimedean surfaces \cite{BengusLasnierShkolnikov2026}. This more recently was used to approach topological questions for real and complex varieties in works in progress with Turgay Akyar and Ilia Zharkov.

More generally, one can start with an arbitrary complex reductive group and consider the analogue of the spherical coamoeba map which depends on the choice of the real form of this group and study projections of holomorphic subvarieties there -- these are again the building blocks of now higher rank non-Abelian phase tropicalizations. Even more generally, starting with an arbitrary real manifold with a connection, its tangent bundle carries a natural almost-complex structure, and so it makes sense to speak about pseudo-holomorphic curves in the total space of the tangent bundle and their projections to the base as generalized coamoebas.

The framework we are developing is intended to find applications in the context of Mathematical Physics, where Abelian coamoebas are already successfully used to visualize Seiberg duality \cite{SeibergDualityCoamoeba2023}, and describe matter fields and superpotential. In addition, coamoebas are essential for reading SYZ picture \cite{StromingerYauZaslow1996} from a tropical variety, and we expect that the non-Abelian coamoebas will play a similar role for its extension.

\vskip 6mm 
\textbf{Acknowledgments:}
The second author is supported by the Simons Foundation, grant SFI-MPS-T-Institutes-00007697, and the Ministry of Education and Science of the Republic of Bulgaria, grant DO1-239/10.12.2024.
Both authors are partially supported by the National Science Fund, Ministry of Education and Science of Bulgaria, contract KP-06-N92/2.

\bibliographystyle{alphaurl}   
\bibliography{bibliography.bib}

@article{Bryant1987,
  author  = {Bryant, Robert L.},
  title   = {Surfaces of mean curvature one in hyperbolic space},
  journal = {Astérisque},
  volume  = {154--155},
  pages   = {321--347},
  year    = {1987}
}

@article{GalvezMartinezMilan2000,
  author  = {Gálvez, Jos{\'e} A. and Mart{\'i}nez, Antonio and Mil{\'a}n, Francisco},
  title   = {Flat surfaces in the hyperbolic 3-space},
  journal = {Mathematische Annalen},
  volume  = {316},
  number  = {3},
  pages   = {419--435},
  year    = {2000},
  doi     = {10.1007/s002080050337}
}

@misc{Passare2004,
  author       = {Passare, Mikael},
  title        = {Coamoebas},
  howpublished = {Talk at the {\em Workshop on Tropical Geometry}},
  year         = {2004}
}

@book{GelfandKapranovZelevinsky1994,
  author    = {Gelfand, Israel M. and Kapranov, Mikhail M. and Zelevinsky, Andrei V.},
  title     = {Discriminants, Resultants, and Multidimensional Determinants},
  publisher = {Birkh{\"a}user},
  address   = {Boston},
  year      = {1994},
  isbn      = {9780817647711}
}

@incollection{Viro1984,
  author    = {Viro, Oleg Ya.},
  title     = {Gluing of plane real algebraic curves and constructions of curves of degrees 6 and 7},
  booktitle = {Topology ({L}eningrad, 1982)},
  series    = {Lecture Notes in Mathematics},
  volume    = {1060},
  publisher = {Springer},
  address   = {Berlin},
  pages     = {187--200},
  year      = {1984}
}

@article{KerrZharkov2018,
  author  = {Kerr, Gabriel and Zharkov, Ilia},
  title   = {Phase tropical hypersurfaces},
  journal = {Geometry \& Topology},
  volume  = {22},
  number  = {6},
  pages   = {3287--3320},
  year    = {2018},
  doi     = {10.2140/gt.2018.22.3287},
  note    = {arXiv:1610.05290}
}

@article{Small1994,
  author  = {Small, Anthony J.},
  title   = {Surfaces of constant mean curvature 1 in {$H^3$} and algebraic curves on a quadric},
  journal = {Proceedings of the American Mathematical Society},
  volume  = {122},
  number  = {4},
  pages   = {1211--1220},
  year    = {1994},
  doi     = {10.1090/S0002-9939-1994-1209429-2}
}

@article{StromingerYauZaslow1996,
  author  = {Strominger, Andrew and Yau, Shing-Tung and Zaslow, Eric},
  title   = {Mirror symmetry is {$T$}-duality},
  journal = {Nuclear Physics B},
  volume  = {479},
  number  = {1--2},
  pages   = {243--259},
  year    = {1996},
  doi     = {10.1016/0550-3213(96)00434-8}
}

@article{SeibergDualityCoamoeba2023,
  author  = {Seong, Rak-Kyeong},
  title   = {Unsupervised machine learning techniques for exploring tropical coamoeba, brane tilings and {Seiberg} duality},
  journal = {Physical Review D},
  volume  = {108},
  number  = {10},
  pages   = {106009},
  year    = {2023},
  doi     = {10.1103/PhysRevD.108.106009},
  note    = {arXiv:2309.05702}
}

@article{BengusLasnierShkolnikov2026,
  author  = {Bengu{\textcommabelow{s}}-Lasnier, Andrei and Shkolnikov, Mikhail},
  title   = {Fibers of phase tropicalizations},
  journal = {International Mathematics Research Notices},
  volume  = {2026},
  number  = {19},
  pages   = {rnag211},
  year    = {2026},
  doi     = {10.1093/imrn/rnag211},
  note    = {arXiv:2601.18519}
}

@article{MikhalkinShkolnikov2022,
  author  = {Mikhalkin, Grigory and Shkolnikov, Mikhail},
  title   = {Non-commutative amoebas},
  journal = {Bulletin of the London Mathematical Society},
  volume  = {54},
  number  = {2},
  pages   = {335--368},
  year    = {2022},
  doi     = {10.1112/blms.12622}
}

@article{PetrovShkolnikovCRABS2024,
  author  = {Shkolnikov, Mikhail and Petrov, Peter},
  title   = {Introduction to {PSL}\(_2\) Phase Tropicalization},
  journal = {Proceedings of the Bulgarian Academy of Sciences},
  volume  = {77},
  number  = {10},
  pages   = {1425--1432},
  year    = {2024},
  doi     = {10.7546/CRABS.2024.10.01}
}

@inproceedings{PetrovShkolnikovGokova2024,
  author    = {Shkolnikov, Mikhail and Petrov, Peter},
  title     = {{PSL}\(_2\) tropicalization and lines on surfaces},
  booktitle = {Proceedings of the G\"okova Geometry-Topology Conference 2024},
  pages     = {1--17},
  year      = {2024},
  note      = {arXiv:2503.10182}
}

@article{KimNisse2021,
  author  = {Kim, Young Rock and Nisse, Mounir},
  title   = {A natural topological manifold structure of phase tropical hypersurfaces},
  journal = {Journal of the Korean Mathematical Society},
  volume  = {58},
  number  = {2},
  pages   = {451--471},
  year    = {2021},
  doi     = {10.4134/JKMS.j200132}
}

@article{MartinUmeharaYamada2009,
  author  = {Mart{\'i}n, Francisco and Umehara, Masaaki and Yamada, Kotaro},
  title   = {Complete bounded null curves immersed in {$\mathbb{C}^3$} and {$SL(2,\mathbb{C})$}},
  journal = {Calculus of Variations and Partial Differential Equations},
  volume  = {36},
  number  = {1},
  pages   = {119--139},
  year    = {2009},
  doi     = {10.1007/s00526-009-0226-5}
}

@article{HeHuangKruczenski2018,
  author  = {He, Yifei and Huang, Changyu and Kruczenski, Martin},
  title   = {Minimal area surfaces in {$\mathrm{AdS}_{n+1}$} and {W}ilson loops},
  journal = {Journal of High Energy Physics},
  volume  = {2018},
  number  = {2},
  pages   = {027},
  year    = {2018},
  doi     = {10.1007/JHEP02(2018)027},
  note    = {arXiv:1712.06269}
}

@article{Frohman1986,
  author  = {Frohman, Charles},
  title   = {Minimal surfaces and {H}eegaard splittings of the three-torus},
  journal = {Pacific Journal of Mathematics},
  volume  = {124},
  number  = {1},
  pages   = {119--130},
  year    = {1986},
  doi     = {10.2140/pjm.1986.124.119}
}

@techreport{Schoen1970,
  author      = {Schoen, Alan H.},
  title       = {Infinite periodic minimal surfaces without self-intersections},
  type        = {Technical Note},
  number      = {TN D-5541},
  institution = {NASA},
  address     = {Washington, D.C.},
  year        = {1970}
}

@article{ShanThomas2024,
  author  = {Shan, Wenpeng and Thomas, Edwin L.},
  title   = {Gradient transformation of the double gyroid to the double diamond in soft matter},
  journal = {ACS Nano},
  volume  = {18},
  number  = {13},
  pages   = {9443--9450},
  year    = {2024},
  doi     = {10.1021/acsnano.3c11101}
}

@article{Beckenbach1933,
  author  = {Beckenbach, Edwin F.},
  title   = {Minimal surfaces in {E}uclidean $n$-space},
  journal = {American Journal of Mathematics},
  volume  = {55},
  pages   = {458--468},
  year    = {1933},
  doi     = {10.2307/2371145}
}

@article{Eisenhart1912,
  author  = {Eisenhart, Luther P.},
  title   = {Minimal surfaces in {E}uclidean four-space},
  journal = {American Journal of Mathematics},
  volume  = {34},
  number  = {3},
  pages   = {215--236},
  year    = {1912},
  doi     = {10.2307/2370220}
}

@article{Weierstrass1866,
  author  = {Weierstrass, Karl},
  title   = {{{\"U}ber die Fl{\"a}chen, deren mittlere Kr{\"u}mmung {\"u}berall gleich Null ist}},
  journal = {Monatsberichte der Berliner Akademie},
  pages   = {612--625},
  year    = {1866}
}

@article{Enneper1864,
  author  = {Enneper, Alfred},
  title   = {Analytisch-geometrische {U}ntersuchungen},
  journal = {Zeitschrift f\"ur Mathematik und Physik},
  volume  = {9},
  pages   = {96--125},
  year    = {1864}
}

@article{Autonne1902,
  author    = {Autonne, L{\'e}on},
  title     = {Sur les groupes lin{\'e}aires, r{\'e}els et orthogonaux},
  journal   = {Bulletin de la Soci{\'e}t{\'e} Math{\'e}matique de France},
  volume    = {30},
  year      = {1902},
  pages     = {121--134},
  doi       = {10.24033/bsmf.665}
}

@book{Thurston1997,
  author    = {Thurston, William P.},
  title     = {Three-Dimensional Geometry and Topology. {V}ol. 1},
  series    = {Princeton Mathematical Series},
  volume    = {35},
  publisher = {Princeton University Press},
  address   = {Princeton, NJ},
  year      = {1997},
  note      = {Edited by Silvio Levy},
  isbn      = {978-0-691-08304-9}
}

@article{Ganchev2008,
  author  = {Georgi Ganchev and Velichka Milousheva},
  title   = {On the Theory of Surfaces in the Four-Dimensional {E}uclidean Space},
  journal = {Kodai Mathematical Journal},
  volume  = {31},
  number  = {2},
  pages   = {183--198},
  year    = {2008},
  }

@article{Ganchev2010,
  author  = {Georgi Ganchev and Velichka Milousheva},
  title   = {Invariants and {B}onnet-type theorem for surfaces in $\mathbb{R}^4$},
  journal = {Central European Journal of Mathematics},
  volume  = {8},
  number  = {6},
  pages   = {993--1008},
  year    = {2010},
  }

@article{Lawson1969,
  author  = {H. Blaine Lawson},
  title   = {Local rigidity theorems for minimal hypersurfaces},
  journal = {Annals of Mathematics},
  volume  = {89},
  number  = {1},
  pages   = {187--197},
  year    = {1969},
  }

@article{Lawson1970,
  author  = {H. Blaine Lawson},
  title   = {Complete minimal surfaces in $S^3$},
  journal = {Annals of Mathematics},
  volume  = {92},
  number  = {3},
  pages   = {335--374},
  year    = {1970},
  }

@article{KutevMilousheva2010,
  author  = {Nikolai Kutev and Velichka Milousheva},
  title   = {Minimal surfaces in $S^3$ foliated by circles},
  journal = {Pacific Journal of Mathematics},
  volume  = {248},
  number  = {2},
  pages   = {335--354},
  year    = {2010},
  }

\vskip 2mm
\begin{center}

\vskip 5mm Velichka Milousheva\\
Institute of Mathematics and Informatics, Bulgarian Academy of Sciences,\\
Acad. G. Bonchev Str. bl. 8, 1113, Sofia, Bulgaria\\
{\it E-mail}: {\tt vmil[at]math.bas.bg}

\vskip 5mm 
Mikhail Shkolnikov\\
Institute of Mathematics and Informatics, Bulgarian Academy of Sciences,\\
Acad. G. Bonchev Str. bl. 8, 1113, Sofia, Bulgaria\\
{\it E-mail}: {\tt m.shkolnikov[at]math.bas.bg}

\end{center}

\end{document}